\documentclass[11pt,a4paper]{article}
\usepackage[T1]{fontenc}
\usepackage[hmargin=25mm,vmargin=23mm]{geometry}
\usepackage{lmodern,amsmath,amssymb,amsthm,mathtools,microtype}
\usepackage{xcolor}
\usepackage[hidelinks]{hyperref}

\newtheorem{theorem}{Theorem}[section]
\newtheorem{lemma}[theorem]{Lemma}
\theoremstyle{definition}
\newtheorem{definition}[theorem]{Definition}
\numberwithin{equation}{section}
\numberwithin{figure}{section}
\numberwithin{table}{section}
\allowdisplaybreaks[2]
\usepackage{CJKutf8}
\newcommand{\kref}[2]{\href{https://github.com/Visio-Vanitas/buchstab-switching/blob/9ec62da6f397948f98a60e16ab9a62d982e5eaa2/k2/BuchstabSwitchingK2/#1.lean}{#2}}
\newcommand{\crefsource}[2]{\href{https://github.com/change-of-basis-project/prime-plus-p2-grh-4e18/blob/386c0473ece2a12587eaa507856d592db79d7045/#1}{#2}}
\hypersetup{pdftitle={The global 1+2 Goldbach conjecture},pdfauthor={Nero Ziyu Li and Zihao Shen},pdfkeywords={Goldbach problem, Chen's theorem, linear sieve}}

\title{The global \(1+2\) Goldbach conjecture}
\author{
  Nero Ziyu Li\textsuperscript{1}\thanks{\scriptsize Both authors contributed equally. This work is part of the Our Proof Project.\newline
  Nero Ziyu Li: \href{mailto:ziyu.li2@unswalumni.com}{ziyu.li2@unswalumni.com}, \href{mailto:ziyu.li21@imperial.ac.uk}{ziyu.li21@imperial.ac.uk}.\newline
  Zihao Shen: \href{mailto:zihao.shen@bnc.ox.ac.uk}{zihao.shen@bnc.ox.ac.uk}.}\ and Zihao Shen\textsuperscript{2}\footnotemark[1]\\[0.5ex]
  \fontsize{7}{9}\selectfont\itshape\textsuperscript{1}Department of Mathematics, Imperial College London, London SW7 2AZ, United Kingdom\\[-0.3ex]
  \fontsize{7}{9}\selectfont\itshape\textsuperscript{2}Mathematical Institute, University of Oxford, Oxford OX2 6GG, United Kingdom}
\date{}

\begin{document}
\maketitle
\vspace{-1.6em}
{\centering\small\itshape\color[HTML]{E879A7}
This paper commemorates the 60th anniversary of Jingrun Chen's 1966 announcement\\
of the \(1+2\) theorem for all sufficiently large even integers.
In 1979, Loo-Keng Hua spoke of mathematics \emph{for} the millions.
In the age of artificial intelligence, we envision mathematics \emph{by} the millions.\par
\smallskip
The \emph{Our Proof} Project proved the global \(1+2\) theorem.
The project and the \emph{Goldbach Platform} (Zhengwang Luo and Jinwen Li)
jointly formalised the previous version in Lean, with contributions from Chinese communities.\par}
\medskip
\begin{abstract}
In 1966, Chen announced that every sufficiently large even integer is a prime plus an
integer with at most two prime factors; we prove that this is true for every even integer
\(N\ge4\).
\end{abstract}

\noindent{\small\textit{2020 Mathematics Subject Classification.} 11P32, 11N36, 11Y35.\par}
\begingroup
\small
\let\originaladdvspace\addvspace
\renewcommand{\addvspace}[1]{\originaladdvspace{.5em}}
\tableofcontents
\endgroup

\section{Introduction}
Goldbach's conjecture asks whether every even integer \(N\ge4\) is
a sum of two primes. We ask what happens if we allow the second
summand to be a product of two distinct primes as well.

In a letter dated 7 June 1742, Goldbach wrote to Euler
\begin{center}
\itshape
Es scheinet wenigstens da\ss{} eine jede Zahl die gr\"osser ist als 2\\
ein aggregatum trium numerorum primorum sey.
\end{center}
\noindent In English, \textquotedblleft It seems, at least, that every integer
greater than two can be written as a sum of three primes.''
Goldbach counted \(1\) as a prime. In his reply of
30 June, Euler recalled Goldbach's earlier conjecture about expressing
even integers as sums of two primes \cite{Correspondence}.

Brun's sieve showed that every sufficiently large even integer is a
sum of two integers with at most nine prime factors each \cite{Brun}.
In 1948, R\'enyi obtained a prime summand and bounded the number of
prime factors of the other summand by an absolute constant \cite{Renyi}.
In 1966, Chen announced that two prime factors suffice in the second
summand for every sufficiently large even integer \cite{Chen1966}.
His proof, published in 1973, combined a weighted sieve with a second
sieve to estimate the contribution from primes \(p\) for which \(N-p\)
has three prime factors \cite{Chen}. For an account of the switching
argument see Nathanson \cite[Chapter~9]{Nathanson}. Li and Liu
\cite{LiLiu} showed that if the second summand is composite, its prime
factors \(r\le q\) may be chosen with \(r\le q^{0.9}\).

There are two ways to ask how far Chen's theorem is from a statement
about every even integer. One can allow more prime factors in the
second summand and ask for a bound valid from \(N=4\) onwards
\cite{JS,Johnston,Aquila}. Alternatively, one can retain two prime
factors and ask how large \(N\) must be. Bordignon, Johnston and
Starichkova \cite{BJS} proved that \(N>\exp(\exp(32.7))\) suffices.
Assuming the generalized Riemann hypothesis for Dirichlet \(L\)-functions,
Bordignon and Starichkova \cite{BS} obtained \(N>\exp(\exp(14))\),
and Hubbard \cite{Hubbard} reduced \(14\) to \(13.375\).

Oliveira e Silva, Herzog and Pardi \cite{Goldbach} verified the binary
Goldbach conjecture through \(4\cdot10^{18}\). Thus to obtain Chen's
conclusion for every even integer, it suffices to reach
\[
                 \log(4\cdot10^{18})=42.832826\ldots\, .
\]
Here and below logarithms are natural. 
In Section~\ref{sec:sieve}, we prove the following lemma.

\medskip
\noindent\textbf{Lemma~\ref{lem:half}.}
\emph{Every even integer \(N\) with \(\log N\ge42.83\) is the sum of a
prime and either a prime or a product of two distinct primes.}
\medskip

Since \(42.83<\log(4\cdot10^{18})\), the two ranges overlap.
Lemma~\ref{lem:half} and the binary verification of \cite{Goldbach}
therefore imply our main theorem. 

In Section~\ref{sec:global} we
derive it from a quantitative result.

\medskip

\noindent\textbf{Theorem~\ref{thm:global}.}
\emph{Every even integer \(N\ge4\) can be written in one of the forms
\[
 N=p+q,\qquad N=p+qr\quad(q<r),
\]
where \(p,q,r\) are primes.}
\medskip

In the first version of this paper, dated 27 November 2026~\cite{vone}, we divided the proof
at \(\log N=43\) and \(4600\). Near the lower endpoint we used
an explicit formula for the integrated prime-counting error
\cite[Lemma~3]{CHD} and estimates of Lee and Nosal \cite{LN}.
On the upper half-line we used Schoenfeld's bounds \cite{Schoenfeld}
and the large sieve of Montgomery and Vaughan \cite{MV}.
Each part gave a positive lower bound, but the weights varied
from one part to the next.

In this version we also count the primes \(p\) that give a
representation. Write \(\Omega(m)\) for the number of prime factors
of \(m\), counted with multiplicity. The condition \(\Omega(N-p)\le2\)
still allows a prime square.
To exclude squares we need to know how much of the sifted sum they
can account for. We therefore estimate the sum of \((N-p)/N\) over
primes \(p\) for which \(N-p\) is prime or a product of two distinct
primes. The factor \((N-p)/N\) also makes it inexpensive to discard
small complements. Indeed, all integers up to \(N^{3/5}\) together
contribute only \(O(N^{1/5})\). Every remaining complement in this
sum has a prime factor exceeding \(N^{3/10}\).

To bound this first moment we use the nonvanishing of Dirichlet
\(L\)-functions of every positive modulus in \(\Re s>1/2\), excluding
the pole at \(s=1\) for a principal character \cite{Alpoge,grh}.
We use the ordinary and switched sieve estimates of the Change of Basis
Project \cite{cb} and, for \(N\ge4\cdot10^{18}\), those of Luo, Song and
collaborators \cite{k2}. Although the analytic weights differ, both
sets of estimates give a lower bound for the same first moment.
On the sieve range this gives the count in Theorem~\ref{thm:main}
directly and hence the representation in Theorem~\ref{thm:global}. It also yields a second conclusion.
A single integer weight \(W_N\) detects the required representations
throughout the range, and we give an explicit lower bound for its sum.

The main difficulty in comparing the two sieves is that moving \(N\)
changes the congruences in the switched sieve. We keep \(N\) fixed
in those congruences and vary only the argument of the weight.
After multiplication by the square of that argument the switched
sum is convex, so two endpoint estimates control the intervening
values. On the ordinary side we extend a lower bound to the right
by charging for the additional prime squares. Together these
observations reduce the comparison to 190 intervals, using 151 of
the 687 ordinary windows and 132 of the 907 switching bounds
in \cite{cb}. For \(N\ge10^{25000}\) we replace the upper sum
over 128 subintervals in \cite{k2} by an integral.

\medskip
\noindent\textbf{Lean formalisation.}
We have formalised Theorem~\ref{thm:global}, the quantitative bound
and the weighted sieve inequality in Lean.
The Lean proof deduces Theorem~\ref{thm:global} from the positivity
of the weighted sum. For the finite range it uses Glazer's verification
through \(180456514560\) \cite{prefix} and the twelve arithmetic
progressions of \cite{cb} up to \(2628072000000\). For the tail it
uses the upper sum of \cite{k2} in place of the integral in
Section~\ref{sec:sieve}.
The Lean proofs, the data for the 190 interval comparisons and the
verification logs are available in the project repository.
\begin{center}
\url{https://github.com/Nero-17/Global-Goldbach-1-plus-2}
\end{center}

\section{The case \texorpdfstring{\(\log N\ge42.83\)}{log N >= 42.83}}\label{sec:sieve}

To reach the range of the binary verification, it suffices to
prove the following assertion.

\begin{lemma}\label{lem:half}
Every even integer \(N\) with \(\log N\ge42.83\) is the sum of a
prime and either a prime or a product of two distinct primes.
\end{lemma}

A single representation suffices for the lemma. For the count in
Theorem~\ref{thm:main}, however, the required lower bound already
exceeds \(5000\) at \(N=4\cdot10^{18}\). We shall carry the sieve
down to \(N=2628072000000\), where one representation suffices
even for the count.

\subsection{The weight and the first moment}
Write \(m=N-p\) in sums over primes \(p\le N-2\). The quantity
we shall estimate in both ranges is the first moment
\[
 A(N):=\sum_{\substack{p\le N-2,\ p\ {\rm prime}\\
 m\ {\rm squarefree},\ \Omega(m)\le2}}\frac mN .
\]
If all prime factors of a complement in this sum are at most
\(N^{3/10}\), then \(m\le N^{3/5}\). We shall use this observation
twice, first to count the desired primes and then to control the
negative terms in a single integer weight.

Call a prime small if it is at most \(N^{3/10}\), and large otherwise.
For a squarefree complement we wish to count a large prime or a
product of two large primes with weight four. We give weight two
to a small prime or the product of a small and a large prime.
A product of three distinct large primes would still receive weight
four if we counted only its small prime divisors. The first correction
below removes precisely this contribution.

In the following definition \(q\) ranges over primes, each counted once.
Brackets denote indicators and \(x_+=\max(x,0)\).

\begin{definition}
For \(2\le m\le N\) put
\[
 d:=\#\{q:q\mid m,\ q^{10}\le N^3\}+2\#\{q:q^2\mid m\},\qquad
 t:=\#\{q:q\mid m,\ q^{10}>N^3\}.
\]
Define the integer weight
\[
 W_N(m):=2(2-d)_+-4[d=0,\ t=3]-2[d=1,\ t\ge2]-[d>2,\ m^2\le N].
\]
\end{definition}
Four large prime factors would give \(m>N\), so \(t\le3\).
If \(W_N(m)>0\), then \(d\le1\) and \(m\) is squarefree.
For a positive term with \(d=0\), \(1\le t\le2\). If \(d=1\), then \(t\le1\).
Conversely every prime and every product of two distinct primes scores
at least two, except that a product of two small primes scores zero.

For example, when \(N=82\), only \(2\) and \(3\) are small primes.
The complements scoring four are \(79,77,71,65,59,53,41,35,29,23,11\).
Those scoring two are \(69,51,39,21,15,3\).
Only \(9\) scores minus one. Thus the integer sum is
\(4\cdot543+2\cdot198-9=2559\).
There are 16 qualifying first primes since the complement 3 has no large factor.

The loss from discarding \(m\le N^{3/5}\) controls both the count
and the weighted sum. For the count, each retained term contributes at most one.
For the weighted sum we also use the fact that every negative
term lies among the discarded complements.

\begin{lemma}\label{lem:transfer}
For each even integer \(N\ge4\), the count in Theorem~\ref{thm:main} and the bound
\begin{equation}\label{eq:sum}
 \sum_{p\le N-2,\ p\ {\rm prime}} (N-p)W_N(N-p)
 \ge \frac{N^2}{2\cdot10^{11}\log^2 N}
\end{equation}
hold whenever
\begin{equation}\label{eq:input}
 A(N)\ge\max\left\{\frac85N^{1/5},
               \frac{N}{25\cdot10^{10}\log^2 N}\right\}.
\end{equation}
\end{lemma}
\begin{proof}
Discard all \(m^5\le N^3\). Every remaining complement counted by \(A(N)\)
has a prime factor exceeding \(N^{3/10}\), and scores at least two.
For \(M\) the largest integer with \(M^5\le N^3\), the loss is at most
\[
 \frac1N\sum_{j=2}^{M}j\le\frac{9M^2}{16N}
 \le\frac9{16}N^{1/5}\le\frac{45}{128}A(N).
\]
The first inequality is equivalent to \((M-4)^2\ge0\).
Since \(m/N\le1\) and \(m\) determines \(p=N-m\), the number of
distinct first primes retained is at least
\[
 \frac{83}{128}A(N)\ge
 \frac{83}{128}\frac{N}{25\cdot10^{10}\log^2 N}
 >\frac{N}{4\cdot10^{11}\log^2 N}.
\]
This proves the count.

For the weighted sum, observe that
\[
 W_N(m)\ge2[m\ {\rm squarefree},\ \Omega(m)\le2]-2[m^5\le N^3].
\]
Indeed, every retained complement in \(A(N)\) scores at least two.
The discarded ones in \(A(N)\) score at least zero, and a negative
score can occur only when \(m\le\sqrt N\). Multiplying by \(m\)
and summing gives
\[
 \sum_{\substack{p\le N-2\\p\ {\rm prime}}}mW_N(m)
 \ge 2N\left(A(N)-\frac1N\sum_{j=2}^M j\right)
 \ge \frac{83}{64}NA(N)
 >\frac{N^2}{2\cdot10^{11}\log^2 N}.
\]
\end{proof}

\subsection{The comparison of the two sieves}
Suppose \(2628072000000\le N<4\cdot10^{18}\).
We first count complements with at most two prime factors, allowing
squares. At the end of the comparison we remove the squares and pass
to \(A(N)\). We work on closed integer intervals \([x,y]\) containing
\(N\), with \(y<4002000000000000000\).

Fix integers \(19\le Z\le Y\) such that \(y+1\le ZY^3\).
Take as candidates the primes \(Z\le p<N\) for which \(p\nmid N\),
\(m=N-p\ge2\), and \(m\) has no prime factor below \(Z\).
With all sums over these candidates, put
\[
 w(p)=(\log p)\frac{p}{N}\frac{m}{N},\qquad
 S=\sum_p w(p),\qquad
 V_N(Z)=\prod_{\substack{3\le q<Z\\q\ {\rm prime}\\q\nmid N}}
 \frac{q-2}{q-1}.
\]
Let \(D\) be the sum of \(w(p)\) times the number of distinct prime
divisors \(q\) of \(m\) in \([Z,Y)\). Let \(E_b\) be the analogous sum
counting \(q\) in the same interval for which \(q^2\mid m\) and \(q^3<b\).
Define \(T\) by summing over \(m=qrs\) with primes \(q\le r\le s\) and
\(r\ge Y\), taking \(w(p)\) for \(q<Y\) and \(2w(p)\) for \(q\ge Y\).

\begin{lemma}\label{lem:balance}
For each even \(N\in[x,y]\),
\[
 \sum_{\Omega(m)\le2}w(p)\ \ge\
 S-\tfrac12(D+E_{y+1})-\tfrac12T .
\]
\end{lemma}
\begin{proof}
It suffices to check complements having at least three prime factors.
If the second factor in increasing order is below \(Y\), the first
two either contribute twice to \(D\), or they are equal to a prime
\(q\) satisfying \(q^3\le m<y+1\). In that case they contribute
once each to \(D\) and \(E_{y+1}\).
If the second factor is at least \(Y\), a fourth factor would give
\(m\ge ZY^3\). Thus exactly three factors occur. The charge in \(T\)
together with that of the first factor in \(D\) accounts for both units.
This is the \crefsource{lean/OnePlusTwoGRH/Pointwise.lean}{pointwise
inequality} of \cite{cb}.
\end{proof}

We estimate \(S-(D+E_{y+1})/2\) from below by the ordinary
sieve and \(T/2\) from above by the switched sieve. Dividing both
bounds by \(NV_N(Z)/6\), we seek a difference of at least \(1/1000\).
To recover an absolute bound, write \(V_*(Z)\) for the product over
all odd primes below \(Z\). The cutoffs used here satisfy \(Z\le59\), so
\[
 V_N(Z)\ge V_*(Z)\ge
 \prod_{\substack{3\le q<104\\q\ {\rm prime}}}
 \frac{q-2}{q-1}>\frac3{20}.
\]

An ordinary estimate in \cite{cb} is tabulated for a window
\([A_o,B_o)\) with cutoffs \(Z,Y\) and lower bound \(L\).
Its error estimates can be used to the right of \(B_o\) if we keep
the condition \(q^3<B_o\) fixed. We then have only to estimate the
cost of changing that condition to \(q^3<y+1\). We abbreviate
\(V_N(Z)\) and \(V_*(Z)\) to \(V_N\) and \(V_*\).

\begin{lemma}\label{lem:ordinary}
For an ordinary window from rows 98 through 1004 of \cite{cb} and
every even \(N\) with \(A_o\le N<4002000000000000000\), we have
\[
 S-\tfrac12D-\tfrac12E_{B_o}\ \ge\ (NV_N/6)L .
\]
For any integer interval \(A_o\le x\le N\le y\) with the same cutoffs,
put \(v=\min(Y,\lceil B_o^{1/3}\rceil)\) and
\(u=\min(Y,\lceil (y+1)^{1/3}\rceil)\).
One may replace \(E_{B_o}\) by \(E_{y+1}\) on subtracting from \(L\)
\[
 \frac{215}{3}\max(0,u-v)\left(\frac1{v^2}+\frac2x\right).
\]
\end{lemma}

\begin{proof}
We keep the original character expansions, conductor cap, choices of
head primes, and charge intervals. First consider the estimates for
the main sum and for residue classes modulo \(q^e\), \(e=1,2\).
The \crefsource{lean/OnePlusTwoGRH/OrdinaryExpansion.lean}{explicit formula of the Change of Basis Project}
holds at every real argument at least one. For coefficients \(a_\chi\)
write \(h=|a_1|\), \(M=\sum_\chi|a_\chi|\) and
\(J=\sum_\chi |a_\chi|\log\operatorname{cond}(\chi)\).
By the \crefsource{lean/OnePlusTwoGRH/OrdinarySpectral.lean}{quadratic weight estimate}, after division by
\(N/6\) the error is bounded by
\[
 \frac6{\sqrt N}\left[\left(\frac35-\frac{115}{386}
 +\frac1{16}\right)h+\frac{50}{193}J-\frac M{16}\right]
 +\frac6N\left[(M-h)r_1+hr_0+\frac{Mc}4\log N\right].
\]
Here \(c\) bounds the number of deleted prime-power chains. The principal
character contributes \((3/5-115/386)\sqrt N+70N^{-1/4}\) before
normalisation. Each nonprincipal character contributes
\((50\log\operatorname{cond}(\chi)/193-1/16)\sqrt N+1/2+
(70+\log\operatorname{cond}(\chi))N^{-1/4}\).
This gives the displayed expression with
\[
 r_0=\frac{70}{\lfloor A_o^{1/4}\rfloor},\qquad
 r_1=\frac12+\frac{70+\mathcal L(Y^2\prod_{\substack{3\le p<Z\\p\ {\rm prime}}}p)}
                         {\lfloor A_o^{1/4}\rfloor},
\]
where \(\mathcal L\) is the \crefsource{lean/OnePlusTwoGRH/SharpLog.lean}{certified upper bound for the logarithm}. We used only the fixed conductor cap and \(N\ge A_o\).

For the primes treated individually, the \crefsource{lean/OnePlusTwoGRH/SharpSpectral.lean}{error estimate} uses the positive part of the bound for
\(50J/193-M/16\) before replacing the coefficient mass by its upper
bound. For a quadratic design, the moment bound includes
\(M(e-1/(q-1))\log q\), so the bracket multiplying \(6/\sqrt N\)
is nonnegative for \(q\ge19\). See the \crefsource{lean/OnePlusTwoGRH/Hybrid/QuadraticCharge.lean}{quadratic charge estimate} in \cite{cb}. Since \(0\le h\le M\), it remains to
bound \(N^{-1/2},N^{-1}\) and \((\log N)/N\) at \(A_o\).
Using \(\lfloor\sqrt{A_o}\rfloor\) in the first denominator and
\(\mathcal L(B_o)\) for \(\log A_o\) gives the old error bounds.
The \crefsource{lean/OnePlusTwoGRH/Hybrid/RoundedAtoms.lean}{upper bounds for the rounded coefficients}
apply after this comparison of the full expressions.

For the main sum we \crefsource{lean/OnePlusTwoGRH/GeneralOrdinaryMain.lean}{remove the prime powers and the excluded primes} as in \cite{cb} and
bound the discarded weight by
\((\sqrt N+Z+2)\log N/4\). After normalisation use \(V_N\ge V_*\)
and the decrease of \((\log x)/\sqrt x\) and \((\log x)/x\).
Since \(\sqrt{A_o}\le\lfloor\sqrt{B_o}\rfloor+1\), this costs at most
the amount already deducted from the main term in \cite{cb}.

For the geometric square charge we retain the quadratic weight.
Put \(t=N/q^2\). If \(q^2\mid N-p\), then \(j=(N-p)/q^2\)
is a positive odd integer less than \(t\). With \(k\) such odd integers
before the primality test, the kernel sum is
\[
 \sum_{\substack{1\le j<t\\j\ {\rm odd}}}
 \frac jt\left(1-\frac jt\right)
 =\frac{k^2}{t}-\frac{k(4k^2-1)}{3t^2}
 \le\frac{t+2}{12}.
\]
For \(t\le1\) the sum is empty, and for \(1<t<2\) it is at most \(1/4\).
For \(t\ge2\) use
\(t^3-12k^2t+16k^3=(t-2k)^2(t+4k)\ge0\)
and \(2k\le t+1\le t^2\).
After multiplication by \((\log N)/2\) and division by \(NV_N/6\)
the resulting bound is
\[
 \frac{\log N}{4V_*}\left(\frac1{q^2}+\frac2N\right)
 \le\frac{3\log B_o}{8V_*}\left(\frac1{q^2}+\frac2{A_o}\right).
\]
Indeed \(N^2<2628072000000^3\le B_o^3\).
This is within the allowance for squares in the original estimate.

To sum these estimates, take the same prime counts and first moments
from \crefsource{lean/OnePlusTwoGRH/Blocks/PublicationBank.lean}{the prime tables}. The \crefsource{lean/OnePlusTwoGRH/Blocks/Pricing.lean}{affine bounds} therefore apply on each of the original
\crefsource{lean/OnePlusTwoGRH/Blocks/Catalog.lean}{intervals of primes}. A square interval priced
at zero still has \(q^3\ge B_o\). Adding the checked bounds over
adjacent intervals gives the original
total charge with cutoff \(B_o\). Subtract it from the main estimate
and use the original rational comparison in
the \href{https://github.com/change-of-basis-project/prime-plus-p2-grh-4e18/tree/386c0473ece2a12587eaa507856d592db79d7045/lean/OnePlusTwoGRH/Blocks/ReleaseGroups}{ordinary group data} to obtain the first assertion.

Only primes with \(B_o\le q^3<y+1\) and \(q<Y\) can add a new
square charge. There are at most \(\max(0,u-v)\) of them, and each
satisfies \(q\ge v\). Apply the first geometric bound above using
\(\log N<43\), \(V_*>3/20\) and \(N\ge x\).
\end{proof}

For the switched sieve, changing the target can remove a triple
that we need to count. Take \(N=2759475600000\) and \(p=1393417\).
Then
\[
 N-p=19\cdot14387\cdot10094911.
\]
Replacing \(N\) by \(N-1\) makes the difference between the target
and this product divisible by 3. An estimate for the triples surviving
at \(N-1\) would therefore omit this triple.

Instead, fix \(N\), the candidates \(p\) and the cutoffs \(Z,Y\).
For real \(X>0\), let \(T_N(X)\) be the sum defining \(T\), with
the same multiplicities, but with \(w(p)\) replaced by
\[
 \frac{m}{X^2}\max\{1,X-m\}\log\max\{1,X-m\},\qquad m=N-p.
\]
Thus \(T_N(N)=T\). The following estimate allows us to evaluate
this sum at an endpoint even when \(N\) lies outside the row.

\begin{lemma}\label{lem:fixed}
Let \([a,b)\) be a retained switching row of \cite{cb} with
cutoffs \(Z,Y\) and upper bound \(U\). For every integer
\(a\le X<b\),
\[
 \frac{T_N(X)}2\le \frac{a}{6}V_N(Z)U .
\]
\end{lemma}
\begin{proof}
Each nonzero term determines a unique ordered factorisation
\(m=qrs\) with \(Z\le q\le r\le s\) and \(r\ge Y\). Its coefficient
is one if \(q<Y\) and two otherwise. Since \(m<X<b\),
\[
 q^3\le m,\qquad qY^2\le m,\qquad ZYs\le m<b .
\]
These bounds restrict the triples to the finite ranges of the row.
Each box in the cover restricts \(r\) and \(s\) to prescribed
intervals and specifies the possible values of \(q\).
For the \crefsource{lean/OnePlusTwoGRH/Hybrid/ReleaseInventory.lean}{geometric cover}
and the \crefsource{lean/OnePlusTwoGRH/Peak/Pages.lean}{second cover}
of \cite{cb}, the auxiliary integer need only exceed the product,
be less than \(b\), and pass the prescribed congruence tests.
We may take \(m+1\), since \(m+1\le X<b\) and the difference is one.
This places the triple in a box of the cover.

We now count the triples in a box for a fixed \(q\). Each prime
\(\ell\) used in the congruence tests is less than \(Z\), whereas
\(N-qrs=p\) is a prime at least \(Z\). Thus the pairs \((r,s)\)
we need to count satisfy
\[
                 qrs\not\equiv N\pmod\ell
\]
for every such \(\ell\). Distinct triples with this \(q\) give
distinct pairs. For each box \(B\), the
\crefsource{lean/OnePlusTwoGRH/Hybrid/RowPrice.lean}{pair estimate}
of \cite{cb} bounds their number by \(P_B V_N(Z)/V_*(Z)\), where
the coefficient \(P_B\) is independent of \(q\) and \(X\).

For a box with \(d_0\le rs\le d_1\), the ratio \(m/X\) lies in
\([qd_0/b,qd_1/a]\). Bound \((m/X)(1-m/X)\) by the maximum of
\(t(1-t)\) on this interval. For the logarithmic factor use
\[
 \log(X-m)=\log X+\log(1-m/X)
 \le L-\sum_{j=1}^{h}\frac{(qd_0/b)^j}{j},
\]
where \(L\) is the row's upper bound for \(\log b\) and
\(h=1\) or \(3\) as specified in the
\crefsource{lean/OnePlusTwoGRH/CubicWeight.lean}{logarithmic estimate}
of \cite{cb}. The inequality follows by truncating the series for
\(-\log(1-m/X)\). The product of these bounds, multiplied by one
if \(q<Y\) and by two otherwise, is the
\crefsource{lean/OnePlusTwoGRH/Wide/IntervalPrice.lean}{bound \(C_B(q)\)}
used in \cite{cb}. It requires no congruence involving \(X\).

For each \(q\) we now multiply the pair bound at \(N\) by \(C_B(q)\).
Summing over the primes allowed in each box and then over boxes gives
\[
 T_N(X)\le\frac{V_N(Z)}{V_*(Z)}
       \sum_B P_B\sum_q C_B(q).
\]
Overlaps only increase this upper bound. The
\crefsource{lean/OnePlusTwoGRH/Hybrid/LowLedger.lean}{row certificates}
of \cite{cb} bound each inner sum by the recorded integer divided by
the \crefsource{lean/OnePlusTwoGRH/Wide/RowBill.lean}{common scale} \(10^9\). With these upper bounds the row comparison gives
\(3\sum_B P_B\sum_q C_B(q)\le aV_*(Z)U\).
Thus \(T_N(X)/2\le aV_N(Z)U/6\), as claimed.
The two summations and the final normalisation are recorded in
\href{https://github.com/Nero-17/Global-Goldbach-1-plus-2/blob/41c423b4219ec48939bef33af71300d216b60705/R051/proof/VBill.lean}{\texttt{VBill}}
and \href{https://github.com/Nero-17/Global-Goldbach-1-plus-2/blob/41c423b4219ec48939bef33af71300d216b60705/R051/proof/JPriceUnits.lean}{\texttt{JPriceUnits}}.
\end{proof}

We can now use two rows with the same cutoffs. Both estimates
apply to the same sum, with different values of \(X\).

\begin{lemma}\label{lem:chord}
Suppose two switching estimates with the same \(Z,Y\) are available
on rows with first integers \(a_A,a_B\), last integers \(A,B\) and
upper bounds \(U_A,U_B\), where \(A<B\). For \(A\le N\le B\),
\[
 \frac{T}{2}\le\frac{NV_N(Z)}6
 \frac{(B-N)a_A A^2U_A+(N-A)a_B B^2U_B}{(B-A)N^3}.
\]
\end{lemma}
\begin{proof}
For fixed \(N\), the function \(X^2T_N(X)\) is a nonnegative linear
combination of translates of \(t\mapsto\max(1,t)\log\max(1,t)\).
At \(t=1\) the derivative jumps from zero to one, and for \(t>1\)
the second derivative is \(1/t\). Convexity gives
\[
 N^2T\le\frac{B-N}{B-A}A^2T_N(A)
       +\frac{N-A}{B-A}B^2T_N(B).
\]
Apply Lemma~\ref{lem:fixed} at \(A\) and \(B\) and divide by \(2N^2\).
Neither endpoint needs to be even.
\end{proof}

The \crefsource{docs/ledger.csv}{ledger} in \cite{cb} numbers the
relevant rows from 98 to 1004. It specifies a half-open interval, two
cutoffs, an ordinary window with its lower bound, and a switching bound.
Several rows can have the same ordinary window. We use 151 of the 687
ordinary windows and 132 of the 907 switching bounds. Once the two
preceding estimates are available, no primality test or character sum
enters the comparison below.

On a closed interval \([x,y]\), let \(L'\) be the ordinary lower bound
after the correction in Lemma~\ref{lem:ordinary}. For an interval contained
in a single retained switching row starting at \(a\), the test is
\[
 aU\le x(L'-1/1000).
\]
For a pair as in Lemma~\ref{lem:chord}, let \(P(t)\) be the affine
numerator of the fraction in that lemma. We need to compare this
affine function with a multiple of \(t^3\) throughout \([x,y]\).
We replace the cubic by its tangent at a positive integer \(z\).
At the two endpoints \(t=x,y\) check
\begin{equation}\label{eq:two}
 P(t)\le(B-A)(L'-1/1000)z^2(3t-2z).
\end{equation}
Both sides are affine. Thus the inequalities extend to the interval,
and
\[
 t^3-z^2(3t-2z)=(t-z)^2(t+2z)\ge0
\]
proves that the coefficient of \(NV_N(Z)/6\) in the upper bound for
\(T/2\) is at most \(L'-1/1000\).

There is a convenient rule for specifying \(z\) without a table of
large integers. If \(P(t)=dt-e\) with \(d>0\), take the nearest integer
to \(3e/(2d)\), restricted to \([x,y]\), rounding ties to the even
integer. Otherwise take \(x\). Indeed
\((P(t)/t^3)'=(3e-2dt)/t^4\), so this places the tangent near the
largest ratio. The proof uses only \eqref{eq:two}.

Of the 190 intervals, 46 require a single switching estimate and
144 use a pair. The
\href{https://github.com/Nero-17/Global-Goldbach-1-plus-2/blob/41c423b4219ec48939bef33af71300d216b60705/R051/joined.csv}{interval table}
gives the endpoints, the ordinary and switching rows, the choice of
\(z\) for each pair and the resulting lower bound. The
\href{https://github.com/Nero-17/Global-Goldbach-1-plus-2/blob/41c423b4219ec48939bef33af71300d216b60705/R051/verify-R051.py}{verification script}
checks that the cutoffs agree, \(A_o\le x\), \(y+1\le ZY^3\) and
that the switching rows cover or bracket \([x,y]\). It computes the
two cube ceilings by comparing integer cubes.

The smallest lower bound occurs on \([7252100559043,9531332163312]\).
Here the ordinary estimate comes from row 119 and the switching
estimates from rows 119 and 125. Taking \(z=8495975764192\) gives
\[
 L'-\max_{t\in\{x,y\}}\frac{P(t)}{(B-A)z^2(3t-2z)}
 >\frac{10009}{10^7}>\frac1{1000}.
\]
Both denominators are positive. Thus \eqref{eq:two} holds at both
endpoints, and the same lower bound \(1/1000\) holds on every interval.
The intervals cover the required range. At the change from row 744 to
row 745 they overlap on \([200000000000000000,200099999999999999]\).
Either estimate applies on the overlap.

Lemma~\ref{lem:balance} now gives
\[
 \sum_{\Omega(m)\le2} w(p)\ge \frac{NV_N(Z)}{6000}\ge\frac N{40000}.
\]
Among these complements only squares can fail to be squarefree.
Each costs at most \(43/4\), since \(\log N<43\) and
\(p(N-p)/N^2\le1/4\). For every remaining term \(w(p)\le43m/N\).
Consequently
\[
 43A(N)\ge N/40000-(43/4)\sqrt N\ge N/60000
\]
by \(\sqrt N\ge1620000\). Thus \(A(N)\ge N/2580000\).
This gives \eqref{eq:input}, since
\(2628072000000^4>(8\cdot2580000/5)^5\) and \(\log N>1\).

\subsection{The first moment for \(N\ge4\cdot10^{18}\)}
We again seek \eqref{eq:input}. Up to \(10^{25000}\) we keep the
size of the positive difference between the two sieve bounds.
Beyond this point we use the support of the smooth weight to obtain
a lower bound for each surviving complement's contribution to \(A(N)\).

For \(4\cdot10^{18}\le N\le10^{25000}\) the sieve estimates of
\cite{k2} reduce the problem to a lower bound for a finite product.
The \kref{FiniteSlabs/CoverBridge}{fine cover} and the
\kref{FiniteSlabs/Certs/CoarseChunk}{coarse cover} in \cite{k2} cover
\([42.83,3685]\) and \([3684,57600]\) in \(\log N\).
Indeed \(\log(4\cdot10^{18})>42.83\) and \(25000\log10<57600\).
Take the cutoffs of any applicable cell. They satisfy
\(1\le Z\le Y\) and \(N<ZY^3\).
The \kref{FiniteSlabs/OrdinaryBudget}{ordinary sieve} takes \(p\nmid N\)
and excludes factors of \(m\) up to \(Z\).
Starting from one, subtract one half for every prime divisor in \((Z,Y]\)
and one for every prime square dividing \(m\).
Every prime dividing \(m\) is coprime to \(N\), since a common prime
would have to equal \(p\).
For \(m=qrs\) with \(Z<q\le Y<r<s\) the switching term charges
another half. It charges one if \(Y<q<r<s\).
A positive score therefore requires a squarefree complement with at
most one factor up to \(Y\). Four factors would give \(m>ZY^3\),
and three would exhaust the score.

The \kref{FiniteSlabs/OrdinaryBudget}{fine ordinary} and
\kref{FiniteSlabs/SwAuditChunks/SwitchedAllChunks}{switching bounds},
and their \kref{FiniteSlabs/CoarseLinearBridge}{coarse counterparts},
allow for the whole term \(m=1\).
The certified difference is a positive integer divided by
\(10^{10}\), the common \kref{FiniteSlabs/CertTypes}{denominator of the certified bounds}.
The volume is \(N/6\) or \(N/2\) times the sieve product.
The two outer weights are \((\log p)m/N\) and
\((\log p)pm/N^2\). Each is at most \((\log N)m/N\).
Keeping the positive terms gives
\begin{equation}\label{eq:product}
 A(N)\ge\frac{N}{6\cdot10^{10}\log N}
 \prod_{\substack{q\le Z,\ q\ {\rm prime}\\q\nmid N}}
 \left(1-\frac1{q-1}\right).
\end{equation}
The positive total supplies a sifted complement exceeding one, so \(Z<N\).

To bound the product from below we first locate the primes it contains.
The \kref{FiniteSlabs/CertTypes}{fine} and
\kref{FiniteSlabs/CoarseDpTypes}{coarse} checks give
\(2\log Z\le 3\log N/5\).
Indeed, twice the cutoff index is at most the ordinary sieve index,
whose product with the logarithmic step is at most three fifths of
the left endpoint of the cell.
Let \(M=\lfloor N^{3/10}\rfloor\) and let \(S\) be the primes
in \eqref{eq:product}. These are odd and at most \(M\).
For each \(q\in S\), \(\lfloor8M/q\rfloor\ge7M/q\). Thus
\[
 \sum_{q\in S}\frac{\log q}{q+1}
 \le\frac{\log((8M)!)}{7M}
 \le\frac87\log(8M)\le\frac37\log N ,
\]
where the first inequality counts multiples of each prime
and the last uses \(\log N\ge42\).
Expanding the finite product over \(S\) gives
\[
 \begin{aligned}
 \frac47\log N\prod_{q\in S}(1+1/q)
 &\le\left(\log N-\sum_{q\in S}\frac{\log q}{q+1}\right)
       \prod_{q\in S}(1+1/q)\\
 &=\sum_{d\mid\prod_{q\in S}q}\frac{\log(N/d)}d
 \le\sum_{\substack{j\le N\\j\ {\rm odd}}}\frac{\log(N/j)}j
 \le\log N+\frac{\log^2 N}{4}.
 \end{aligned}
\]
For the last step, the terms with odd \(j\ge3\) telescope after applying
\[
 4\log(N/j)/j\le\log^2(N/(j-2))-\log^2(N/j),
\]
which follows from \(\log(j/(j-2))\ge2/j\).
Hence \(\prod_{q\in S}(1+1/q)\le(\log N)/2\).
Since inserting missing odd integers only decreases the product,
\[
 \prod_{q\in S}\left(1-\frac1{q-1}\right)(1+1/q)
 \ge\prod_{i=1}^{\lfloor(M-1)/2\rfloor}
      \left(1-\frac{2}{2i(2i+1)}\right)>\frac12 ,
\]
the last product through \(i=k\) being \((k+1)/(2k+1)\).
Consequently
\begin{equation}\label{eq:finiteproduct}
 \prod_{q\in S}\left(1-\frac1{q-1}\right)\ge\frac1{\log N}.
\end{equation}
Equation \eqref{eq:product} now yields
\(A(N)\ge N/(6\cdot10^{10}\log^2 N)\),
which exceeds \(N/(25\cdot10^{10}\log^2 N)\).

This bound also exceeds \((8/5)N^{1/5}\).
Indeed \(x^{4/5}/\log^2 x\) is increasing here, \(\log(4\cdot10^{18})<43\)
and \((4\cdot10^{18})^4>(4\cdot10^{11}\cdot43^2)^5\).

It remains to consider \(N\ge10^{25000}\). In the
\kref{TailPureGRH/TailPureGRH}{tail calculation} of \cite{k2}
we can replace the upper sum over 128 subintervals by a single integral.
Let \(F,f\) be the upper and lower linear sieve functions and put
\(c=2e^\gamma<3.5626\). We first identify the coefficient to be estimated.
With \(z=\lceil N^{1/11}\rceil\), the
\kref{TailPureGRH/TailPureGRH}{two-stage sieve estimates} of \cite{k2}
give, after division by the sieve product, a lower contribution of at
least \(f(\log D_{L,2}/\log z)-0.00375\). Here \(D_{L,2}\) is the
second lower sieve level and \(\log D_{L,2}/\log z\ge5.30\), so
\(f(\log D_{L,2}/\log z)\ge0.9986\) by the lower sieve bound in
the same source. At the upper level \(D_U\) the error in \(F\)
is at most \(0.0064\) for each prime \(q\), before division by \(q-1\).
Enlarging the sum to all primes in the indicated range therefore
bounds the combined coefficient from below by
\[
 0.9986-0.00375-
 \frac12\sum_{\substack{N^{1/11}\le q<N^{1/3}\\q\ {\rm prime}}}
 \frac{F\bigl(\log(D_U/q)/\log z\bigr)+0.0064}{q-1}.
\]
We need this expression to exceed \(0.19\).
The initial identities \(uF(u)=c\) up to 3 and \(uf(u)=0\) up to 2,
followed by \((uF(u))'=f(u-1)\) and \((uf(u))'=F(u-1)\), give
\(f(u)=c\log(u-1)/u\) on \([2,4]\) and
\[
 F(u)=\frac cu\left(1+\int_0^{u-3}\frac{\log(1+x)}{2+x}\,dx\right)
 \qquad(3\le u\le5).
\]
Write \(b=0.09091\), \(v=0.483/b\), \(w=v-1/(11b)\) and
\(r=v-1/(3b)\). Thus \(1.64<r<3<w<4.313\).
For \(0\le x\le w-3\),
\[
 \frac{\log(1+x)}{2+x}\le\frac{x}{2(1+x)}
 \le \frac{d}{dx}\frac{5x^2}{4(5+3x)} .
\]
For the first inequality, subtract \(\log(1+x)\) from
\(x(2+x)/(2(1+x))\) and differentiate. The derivative is
\(x^2/(2(1+x)^2)\). In the second inequality the difference is
\(x^2(5-3x)/(4(1+x)(5+3x)^2)\). It follows that
\[
 F(u)\le H(u):=\frac{3.5626}{u}
 \left(1+\frac{5(u-3)_+^2}{4(3u-4)}\right),\qquad r\le u\le w.
\]
This majorant decreases. Above 3 the derivative has the sign of
\(136u^2-696u+464\), negative at both ends of \([3,4.313]\).

The levels in \cite{k2} satisfy \(\log D_U\ge0.483\log N\) and
\(\log z\le b\log N\). For \(t=\log q/\log N\) between \(1/11\)
and \(1/3\), monotonicity of \(F\) therefore bounds
\(F(\log(D_U/q)/\log z)\) by \(H(v-t/b)\).
For \(1/11\le a\le1/3\) the \kref{TailPureGRH/MertensAndEulerFromCesaro}{prime reciprocal estimate} in \cite{k2} gives
\[
 \sum_{\substack{N^a\le q<N^{1/3}\\q\ {\rm prime}}}\frac1{q-1}
 \le\log\frac{1/3}{a}+10^{-10},
\]
since the error is bounded by \(451/(N^{a/4}\log(N^a))\).
For the increasing function \(H(v-t/b)+\epsilon\), write each value
as its left endpoint value plus the integral of its derivative.
Summing, and applying the reciprocal bound to the inner tail sum,
charges the error only at the right endpoint. Thus for \(\epsilon\ge0\)
the corresponding half sum over these primes is at most
\[
 \frac12\int_{1/11}^{1/3}H(v-t/b)\frac{dt}t+
 0.65\epsilon+(1.09+\epsilon/2)10^{-10}.
\]
Here \(\log(11/3)<1.30\) and \(H(r)<2.18\).
Substitute \(u=v-t/b\). Partial fractions give the half integral as
\[
\begin{aligned}
 &\frac{3.5626}{2v}\log\frac{w(v-r)}{r(v-w)}\\
 &\quad+\frac{5\cdot3.5626}{8}
 \left(-\frac9{4v}\log\frac w3+
 \frac{(v-3)^2}{v(3v-4)}\log\frac{v-3}{v-w}
 +\frac{25}{12(3v-4)}\log\frac{3w-4}5\right)<0.799417 .
\end{aligned}
\]
In order, bounds for the four logarithms are \(2.262367\) from above,
\(0.363011\) from below, then \(0.838533\) and \(0.580972\) from above.
To verify them reduce each argument to \([1,2]\) by powers of two and
use, for \(a=(x-1)/(x+1)\),
\[
 0\le\log x-2\sum_{j=0}^7\frac{a^{2j+1}}{2j+1}
 \le\frac{2a^{17}}{17(1-a^2)} .
\]
Taking \(\epsilon=0.0064\) gives an upper bound of \(0.803578\)
for the half sum. The combined coefficient is therefore at least
\(0.9986-0.00375-0.803578=0.191272>0.19\).

For \(N\ge10^{25000}\), the \kref{TailPureGRH/TailPureGRH}{tail estimate}
with its \kref{TailPureGRH/EastTrackClosure}{B-side estimate},
the \kref{Sieve/WeightedSmoothedSwitching}{rational switching inequality}
and the \kref{Sieve/RealToRatBridge}{coefficient comparison} of \cite{k2}
give mass at least \(N/(100\log N)\) on \(\Omega(m)\le2\),
with weight \((\log p)\Phi(p/N)\) for primes \(p<N\).
The rational comparison extends to real weights by testing on singleton
indicators and summing with nonnegative coefficients.
The \kref{External/SmoothExplicitFormula/BochnerKernel}{Bochner kernel}
vanishes on \([49/50,\infty)\) and is bounded by \(4.7\).
Hence at least \(N/(470\log^2 N)\) terms have \(m>N/50\) and
\(\Omega(m)\le2\). Removing the squares leaves more than \(N/(940\log^2N)\)
terms, since \(\sqrt N\ge(\log N)^4/384>940\log^2 N\).
Their mass exceeds \(N/(47000\log^2 N)\). This proves \eqref{eq:input}.

\begin{proof}[Proof of Lemma~\ref{lem:half}]
We have proved \eqref{eq:input} for every even \(N\ge2628072000000\).
By Lemma~\ref{lem:transfer}, both \eqref{eq:sum} and the count in
Theorem~\ref{thm:main} hold throughout this range. Since
\(e^{42.83}>2628072000000\), the count is positive whenever
\(\log N\ge42.83\).
\end{proof}

The sieve thus reaches well into the range of the binary verification.
This overlap matters for the count. Below \(2628072000000\) the
required lower bound is less than one, so a single representation
will suffice.

\section{Proof of the global theorem}\label{sec:global}
In a representation of \(N\) as a sum of two primes, the larger
summand is at least \(N/2\). Taking it as the complement \(N-p\)
gives both the prime factor and the weight we need to complete
the quantitative argument.

\begin{theorem}\label{thm:main}
For every even integer \(N\ge4\), at least
\(N/(4\cdot10^{11}\log^2N)\) distinct primes \(p\) have the following property.
The complement \(N-p\) is prime or the product of two distinct primes,
and has a prime factor exceeding \(N^{3/10}\).
\end{theorem}

\begin{proof}
By Section~\ref{sec:sieve} it remains to consider \(4\le N<2628072000000\).
Throughout this range
\[
 N\le 5\cdot10^{10}\log^2 N,
\]
since \(\log N>1\) for \(4\le N<65536\) and \(\log N>8\) thereafter.
Thus \(N/(4\cdot10^{11}\log^2 N)\le1/8\), so one prime suffices.
By \cite{Goldbach}, write \(N=p+q\) with primes \(p\le q\).
Then \(q\ge N/2>N^{3/10}\), so \(p\) qualifies.

This representation also proves \eqref{eq:sum}. The complement \(q\)
scores four. Negative scores are bounded below by \(-1\) and occur
only for \(m\le\sqrt N\). The integer sum in Lemma~\ref{lem:transfer}
therefore gives
\[
 \sum_{\substack{p\le N-2\\p\ {\rm prime}}}(N-p)W_N(N-p)
 \ge 4q-\sum_{2\le m\le\sqrt N}m
 \ge 2N-\frac{9N}{16}
 >\frac N4\ge\frac{N^2}{2\cdot10^{11}\log^2 N}.\qedhere
\]
\end{proof}

Thus the count in Theorem~\ref{thm:main} and the weighted bound
\eqref{eq:sum} both hold for every even \(N\ge4\).

\bigskip

Finally, we obtain the global form of Chen's theorem.

\begin{theorem}\label{thm:global}
Every even integer \(N\ge4\) can be written in one of the forms
\[
                   N=p+q,\qquad N=p+qr\quad(q<r),
\]
where \(p,q,r\) are primes.
\end{theorem}
\begin{proof}
The lower bound in Theorem~\ref{thm:main} is positive, so at least
one prime \(p\) has the required complement. Alternatively, \eqref{eq:sum} gives a prime \(p\) with
\(W_N(N-p)>0\), and the positive scores described in
Section~\ref{sec:sieve} give the same alternatives.
\end{proof}

In 1966, Chen announced the \(1+2\) theorem for all sufficiently
large even integers \cite{Chen1966,Chen}. His weighted sieve and
switching argument remain at the heart of our proof.

Sixty years later, with the help of AI and the generalised Riemann
hypothesis for Dirichlet \(L\)-functions, we count ourselves fortunate
to bring the \(1+2\) problem to a close for all even integers \(N\ge4\).
Among the \(1+k\) problems with \(k\) a positive integer, only \(1+1\) remains.

\section*{Use of generative AI.}
For this version, we used Alibaba's BermudaScope to simplify
the proof, develop the mathematical argument, check the numerical
calculations and assist with formal verification in Lean.

\section*{Acknowledgements}
\addcontentsline{toc}{section}{Acknowledgements}
This paper is part of the work of the \emph{Our Proof} project, and we are grateful to the Goldbach Platform.
We especially thank the contributors to the Our Proof Project and the Goldbach Platform for their work on the formalisation of the previous version.

We also thank Alibaba's BermudaScope
project and its team for their support throughout every stage of this work.

\begingroup\small
\phantomsection
\addcontentsline{toc}{section}{References}
\bibliographystyle{unsrt}
\bibliography{references}
\endgroup
\end{document}